\documentclass{amsart}
\usepackage{amsmath,amsfonts,amsthm,amssymb,indentfirst,epic,xurl,graphics,needspace}

\newtheorem{theorem}{Theorem}
\newtheorem{lemma}[theorem]{Lemma}
\newtheorem{corollary}[theorem]{Corollary}
\newtheorem{proposition}[theorem]{Proposition}

\newtheorem{conventions}[theorem]{Conventions}
\numberwithin{equation}{section}
\numberwithin{theorem}{section}

\renewcommand{\r}{\mathrm}

\begin{document}

\begin{center}
\texttt{Comments, corrections,
and related references welcomed, as always!}\\[.5em]
{\TeX}ed \today
\\[.5em]
\vspace{2em}
\end{center}

\title[Modules of finite length]%
{On the structures of modules of finite length}
\thanks{%
Readable at \url{http://math.berkeley.edu/~gbergman/papers/}.
}


\author{George M.\ Bergman}
\address{Department of Mathematics\\
University of California\\
Berkeley, CA 94720-3840, USA}
\email{gbergman@math.berkeley.edu}

\begin{abstract}
We first consider modules $M$ of length $\!2\!$ over a ring $R.$
These can be classified according to whether $M$ has one or more
than one length-$\!1\!$ submodules, and also as to whether the
\mbox{length-$\!1\!$} sub{\em factors} of $M$ belong to one or
two isomorphism classes, giving four sorts of length-$\!2\!$ modules.
In Sections~\ref{S.length_2}-\ref{S.length_2+}
we give several characterizations of each of these four classes, and
note examples and properties of such modules.

We then turn to modules $M$ of arbitrary finite length $n.$
The case where the $n$ subfactors of $M$ are pairwise nonisomorphic
is studied in Sections~\ref{S.non_iso}-\ref{S.non_iso+}.
It is shown, inter alia,
that the lattice of submodules of $M$ must then be distributive,
and that every length-$\!n\!$ distributive lattice occurs in this way.

For general modules of length $n$ we do not have such
strong results, but we note in Section~\ref{S.general}
some facts about them, and large classes of examples.
\end{abstract}
\maketitle

\section{Generalities}\label{S.gen}

Here are some general conventions that we will follow:

\begin{conventions}\label{C.gen}
Rings are understood to be associative and unital.
An idempotent element of a ring $R$ other than $0$ or~$1$
will be called a {\em nontrivial} idempotent.
A nilpotent element other than $0$
will be called a {\em nontrivial} nilpotent.

Module will mean {\em right} module unless the contrary is stated.
A {\em simple} module is
a nonzero module with no proper nonzero submodules.
A module $M$ is said to have {\em finite length} if it has
a finite composition series
{\rm(}a chain $\{0\} = M_0 < M_1 < \dots < M_n = M$
with all factor-modules $M_i/M_{i-1}$ simple{\rm)}.
By the Jordan–Hölder Theorem
\cite[Theorem~3.2.1]{MH+NG+VVK}, \cite{Wiki_J-H},
for each finite-length module $M,$
the number $n$ of steps in all composition series is the same.
Their common value is called the {\em length} of $M.$

The automorphism group and
endomorphism ring of a module $M$ will be denoted ${\rm Aut}(M)$
and ${\rm End}(M)$ respectively.
\end{conventions}

And here are two easy observations we will use.
Clearly,
\begin{equation}\begin{minipage}[c]{35pc}\label{d.simple}
a module $N$ is simple if and only if it has length~$\!1.\!$
\end{minipage}\end{equation}

Also note that
\begin{equation}\begin{minipage}[c]{35pc}\label{d.D}
the endomorphism ring of a simple module $N$ is a division ring.
\end{minipage}\end{equation}
Indeed, $N$ being simple implies that every nonzero
endomorphism has all of $N$ as image and has zero kernel, hence
is invertible.

\section{The classification of length-$\!2\!$ modules}\label{S.length_2}

The four sorts of length-$\!2\!$ modules are characterized in the
following four propositions.
I have been told that this fourfold classification is folklore, but
it is apparently not in the literature.
(These propositions, and the related observations
in section~\ref{S.length_2+}, will be called
on at several places in the later sections on length-$\!n\!$ modules.)

\begin{proposition}\label{P.1}
If $M$ is an $\!R\!$-module of length~$\!2,\!$
the following conditions are equivalent:

{\rm(i)} \ $M$ is the direct sum of two isomorphic length-$\!1\!$
submodules.

{\rm(ii)} \,$M$ has two isomorphic length-$\!1\!$ submodules.

{\rm(iii)} $M$ has more than two length-$\!1\!$ submodules.

{\rm(iv)} $\mathrm{End}(M)$ is isomorphic
to the matrix ring $\mathrm{M}_2(D)$ for some
division ring $D.$

{\rm(v)} \ $\mathrm{End}(M)$ has at least one noncentral idempotent.

\end{proposition}

\begin{proof}
Clearly, (i)$\!\implies\!$(ii).
To get (ii)$\!\implies\!$(iii), let $i: N_0\to N_1$ be an isomorphism
between distinct length-$\!1\!$ submodules of $M.$
Since $N_0$ and $N_1$ are distinct and of length~$\!1,\!$ they have
intersection $\{0\},$ hence as $M$ has length~$\!2,\!$
$M = N_0\oplus N_1,$ and the graph of $i$ in that direct sum
is a length-$\!1\!$ submodule distinct from both summands.

To get (iii)$\!\implies\!$(i), let $N_0,\,N_1,\,N_2$
be distinct length-$\!1\!$ submodules of~$M.$
As above, we must have $M = N_0\oplus N_1.$
It is easy to deduce that $N_2< N_0\oplus N_1$ must be the
graph of an isomorphism between $N_0$ and $N_1,$ giving~(i);
so (i)-(iii) are equivalent.

In view of~\eqref{d.D}, (i)$\!\implies\!$(iv),
and clearly (iv)$\!\implies\!$(v).
We shall complete our proof by showing (v)$\!\implies\!$(ii).

Let $e\in\mathrm{End}(M)$ be a noncentral idempotent.
Since $e$ can be neither the identity nor the zero endomorphism,
it must be the projection of $M$ onto the first
summand of a decomposition $M = N_0\oplus N_1$ where $N_0$ and $N_1$
are proper nonzero submodules of $M,$ hence each of length~$\!1.\!$
Let $u \in\mathrm{End}(M)$ fail to commute with $e.$
Then $u$ must fail to carry either $N_0$ or $N_1$ into itself.
In the former case, $u(N_0),$ being a nonzero image of
the length-$\!1\!$ module $N_0,$ must be isomorphic thereto,
and since it is distinct from $N_0,$ this proves~(ii);
in the latter case, the corresponding observation holds for $u(N_1).$
\end{proof}

\begin{proposition}\label{P.2}
If $M$ is an $\!R\!$-module of length~$\!2,\!$
the following conditions are equivalent:

{\rm(i)} \ $M$ is the direct sum of two {\em nonisomorphic}
length-$\!1\!$ submodules.

{\rm(ii)} \,$M$ has two nonisomorphic length-$\!1\!$ submodules.

{\rm(iii)} $M$ has exactly two length-$\!1\!$ submodules.

{\rm(iv)} \,$\mathrm{End}(M)$ is the direct product $D_0\times D_1$
of two division rings.

{\rm(v)} \ $\mathrm{End}(M)$ has a nontrivial {\em central} idempotent.
\end{proposition}

\begin{proof}
As noted in the proof of the preceding result, if a
length-$\!2\!$ module $M$ has two distinct length-$\!1\!$ submodules,
it will be their direct sum, and other length-$\!1\!$ submodules
of $M,$ if any, will be graphs of isomorphisms between them.
From this we see that
(i)$\!\implies\!$(iii)$\!\implies\!$(ii)$\!\implies\!$(i).

Since there can be no nonzero homomorphisms between nonisomorphic
length-$\!1\!$ modules, we see in view of~\eqref{d.D} that
(i)$\!\implies\!$(iv); and clearly (iv)$\!\implies\!$(v).

Given a central idempotent $e$ as in~(v), we get a direct sum
decomposition $M = eM \oplus (1-e)M,$
with both summands necessarily of length~$\!1.\!$
If, in contradiction to~(iii), $M$ had another length-$\!1\!$
submodule $N,$ then
$N$ would be the graph of an isomorphism from $eM$ to $(1-e)M,$
which would induce an endomorphism of $M$ carrying the former
submodule to the latter; and such an endomorphism would not
commute with~$e,$ contradicting its centrality.
So (v)$\!\implies\!$(iii), completing the proof.
\end{proof}

\begin{proposition}\label{P.3}
If $M$ is an $\!R\!$-module of length~$\!2,\!$
the following conditions are equivalent:

{\rm(i)} \ $M$ has a unique length-$\!1\!$
submodule $N,$ and $M/N\cong N.$

{\rm(ii)} \,$\mathrm{End}(M)$ has at least one nonzero noninvertible
element, and all its noninvertible elements have square zero.

{\rm(iii)} $\mathrm{End}(M)$ has no nontrivial idempotents,
but does have at least one nonzero noninvertible element.
\end{proposition}

\begin{proof}
Assuming~(i), we can construct a nonzero noninvertible
endomorphism of $M$ as a composite
$M\twoheadrightarrow M/N \overset{\sim}{\to} N\hookrightarrow M.$
Moreover, {\em any} nonzero noninvertible endomorphism $f$ of $M$
must have as its kernel and image proper nonzero submodules, hence
both its kernel and image must be $N,$ hence $f^2=0,$ proving~(ii).

Clearly (ii)$\!\implies\!$(iii).

Note that since $M$ has length~$\!2,\!$ it must have a length-$\!1\!$
submodule.
If it had more than one, then in view of the length hypotheses,
it would be the direct sum of any two of them, and the
projection onto one of these direct factors would be a nontrivial
idempotent endomorphism.
Hence the first assertion of~(iii) implies the first assertion of~(i).
Given that assertion, and letting $u\in\mathrm{End}(M)$
be a nonzero noninvertible element as in~(iii),
both the kernel and the image of $u$ must be the $N$ of~(i), so
\begin{equation}\begin{minipage}[c]{35pc}\label{d.M/N}
$M/N\,=\,M/\mathrm{ker}(u)\,\cong\,u(M)\,=\,N,$
\end{minipage}\end{equation}
completing the proof that~(iii)$\!\implies\!$(i).
\end{proof}

We now come to the last of our four cases,
which in some ways is the most peculiar
(we will see in Section~\ref{SS.4_oE_&_not}
that there are no such modules if $R$
is commutative), but which nevertheless has the most elegant
characterization,~(ii) below,
in terms of the structure of $\mathrm{End}(M).$

\begin{proposition}\label{P.4}
If $M$ is an $\!R\!$-module of length~$\!2,\!$
the following conditions are equivalent:

{\rm(i)} \ $M$ has a unique length-$\!1\!$
submodule $N,$ and $M/N\not\cong N.$

{\rm(ii)} \,$\mathrm{End}(M)$ is a division ring.

{\rm(iii)} $\mathrm{End}(M)$ has no nontrivial idempotents
and no nontrivial nilpotents.
\end{proposition}

\begin{proof}
Given the first condition of~(i), any nonzero noninvertible
endomorphism of $M$
would have to have $N$ as both its kernel and its image, which
would contradict the second condition of~(i); so~(i) implies
that every nonzero endomorphism of $M$ is invertible, giving~(ii).
Clearly, (ii)$\!\implies\!$(iii).

Now assume~(iii).
As in the proof of Proposition~\ref{P.3}, the first condition
of~(iii) implies the first condition of~(i).
If the second condition of~(i) failed, we would thus be in
the situation of Proposition~\ref{P.3}(i), hence by condition~(ii) of
that proposition, $M$ would
have a nontrivial nilpotent endomorphism, contradicting~(iii).
So~(iii) implies~(i).
\end{proof}

Comparing the conditions~(i)
of the above four propositions, we see that
\begin{equation}\begin{minipage}[c]{35pc}\label{d.4}
every length-$\!2\!$ module $M$ over a ring $R$ satisfies
the equivalent conditions of one and only one of
Propositions~\ref{P.1}-\ref{P.4}.
\end{minipage}\end{equation}

\needspace{2em}
\section{Further observations on length-$\!2\!$
modules}\label{S.length_2+}

We first need

\subsection{One more fact about length-$\!1\!$
modules}\label{SS.length_1}
\ %

On the one hand,
\begin{equation}\begin{minipage}[c]{35pc}\label{d.AutN_trans}
if $R$ is a {\em commutative} ring, or more generally, a ring in which
every right ideal is $\!2\!$-sided (e.g., a division ring),
then for every length-$\!1\!$ $\!R\!$-module $N,$
the group $\mathrm{Aut}(N)$ is transitive on nonzero elements of~$N.$
Equivalently, for all $x\in N\setminus\{0\},$ the map
$\mathrm{End}(N)\to N$ given by $\alpha\mapsto \alpha(x)$ is bijective.
\end{minipage}\end{equation}

Indeed, under the above hypothesis on $R,$
if $N$ is a length-$\!1\!$ module, then
given any $x\in N\setminus\{0\},$ i.e., any generator
of $N,$ consider any other element $y\in N\setminus\{0\},$ which
we may write $y=xu$ for some $u\in R.$
The annihilator of $x$ in $R$ is a right ideal, hence by
hypothesis a $\!2\!$-sided ideal, hence closed under {\em left}
multiplication by $u,$ hence every element of $R$ annihilating $x$
also annihilates $xu;$ so we get an endomorphism of $N=xR$ taking
$x$ to $xu=y,$ which, since $y$ was chosen to be nonzero and
$N$ has length~$\!1,\!$ is an automorphism, giving the first assertion.
Since $N$ is simple, $\mathrm{End}(N) = \mathrm{Aut}(N)\cup\{0\},$
so the above conclusion is equivalent to the surjectivity of the map
$\mathrm{End}(N)\to N$ described.
That map is also one-to-one, since an endomorphism
of $N$ is determined by where it takes the generator~$x.$

However, for general noncommutative $R,$
the conclusions of~\eqref{d.AutN_trans} do not hold.
For example, if for some $n>1$ (e.g., $n=2)$ $R$ is the
ring $\mathrm{M}_n(D)$ of
$n\times n$ matrices over a division ring $D$ (e.g., a field),
and $N$ is the right $\!R\!$-module $D^n$ of length-$\!n\!$ rows,
which is simple as an $\!R\!$-module, then
the annihilator in $R$ of the element of $N$ with a $1$ in $\!i\!$-th
position and $\!0\!$'s elsewhere clearly depends on $i;$ so
$\mathrm{Aut}(N)$ is far from transitive on nonzero elements.
(In this case $\mathrm{End}(N)\cong D,$ where each $a\in D$ acts
by left multiplication on all coordinates.)

\subsection{Back to length-$\!2\!$ modules}\label{SS.length_2}

The classification of length-$\!2\!$ modules developed in
Section~\ref{S.length_2}
concerned their structure in terms of submodules,
factor-modules, and endomorphisms, but not in terms of elements.
If we brought in the latter, we would get further subdivisions.

In particular, the situation of Proposition~\ref{P.1}, where $M$
is the direct sum of two copies of a length\nobreakdash-$\!1\!$
module $N,$ could be subdivided, as in the
above subsection, according to whether
$\mathrm{Aut}(N)$ is transitive on nonzero elements of~$N.$
If it is not transitive, then the
module $M\cong N\oplus N$ can be generated by
a single element, namely any element $a$ whose components in
those two summands are in different orbits of $\mathrm{Aut}(N),$
since these components will then have different annihilators in $R,$ so
on multiplying $a$ by an element annihilating one but not the
other, we get an element $au$ with only one nonzero component, and
we see that $a$ and $au$ generate~$M,$ hence so does~$a.$
In contrast, if $\mathrm{Aut}(N)$ is
transitive on nonzero elements, so that any two nonzero elements
of $N$ have the same annihilator in $R,$ then
$N\oplus N$ cannot be generated by a single element, since,
for example, an element with nonzero components in both coordinates
cannot have a multiple with one coordinate zero and the other nonzero.

Proposition~\ref{P.1} also ignores the possibility of
subdividing the class of modules $M$ considered in terms of
{\em how many} length-$\!1\!$ submodules $M$ has.
In fact
\begin{equation}\begin{minipage}[c]{35pc}\label{d.cardEnd}
for $M\cong N\oplus N$ as in Proposition~\ref{P.1}, the number of
length-$\!1\!$ submodules of $M$ is
$1+\mathrm{card(End}(N))= 2+\mathrm{card(Aut}(N)).$
\end{minipage}\end{equation}
This can be seen by noting that the length-$\!1\!$ submodules
of $N\oplus N$ other than $\{0\}\oplus N$
are precisely the graphs of endomorphisms of~$N.$

\subsection{Rings over which modules as in Proposition~\ref{P.4} do
and do not exist}\label{SS.4_oE_&_not}
\ %

On the one hand, I claim that
\begin{equation}\begin{minipage}[c]{35pc}\label{d.No_4th_case}
if (as in~\eqref{d.AutN_trans} above)
$R$ is commutative, or, more generally, if every right ideal
of $R$ is $\!2\!$-sided, then $R$ has no
modules $M$ satisfying the equivalent conditions
of Proposition~\ref{P.4}.
\end{minipage}\end{equation}

Indeed, if $M$ is a length-$\!2\!$ module having a
unique length-$\!1\!$ submodule $N,$ let $x$ be
an element of $M\setminus N.$
Since $x$ does not lie in $N,$ we must have $xR=M.$
Hence for some $u\in R$ we will have
\begin{equation}\begin{minipage}[c]{35pc}\label{d.N=xuR}
$N\ =\ x\,u\,R.$
\end{minipage}\end{equation}
Now the ``right ideals are $\!2\!$-sided'' condition
of~\eqref{d.No_4th_case}
implies that the annihilator in $R$ of $x$ is closed under left
multiplication by members of $R,$ hence annihilates $xu,$
hence that the submodule $xuR=N$ is a homomorphic image of $xR=M.$
But the kernel of a surjective homomorphism $M\to N$ must
be a proper nonzero submodule of $M,$ hence must be $N,$
so $N\cong M/N,$ so $M$ must be as in Proposition~\ref{P.3},
rather than Proposition~\ref{P.4}.

On the other hand, an easy class of examples of rings
$R$ {\em not} satisfying the hypothesis of~\eqref{d.No_4th_case}
which {\em do} have modules $M$ as in Proposition~\ref{P.4} was
pointed out to me independently by both Ken Brown and
Dolors Herbera: \
Let $R$ be the ring of upper triangular $2\times 2$ matrices over any
division ring $D,$ and $M$ the right $\!R\!$-module of length-$\!2\!$
row vectors over $D.$
It is easy to see that the elements that generate $M$ are
those with nonzero first component; hence that the elements
with first component zero form the unique proper nonzero submodule.
Calling that submodule $N,$ we see that the matrix $e_{11}\in R$
acts as the identity on $M/N$ but annihilates $N;$ so these
are nonisomorphic, i.e., $M$ satisfies Proposition~\ref{P.4}(i).

\subsection{Some curious examples}\label{SS.curious}
The obvious example of a module as in Proposition~\ref{P.2}
is the free module on one generator over the direct product $R$
of two division rings, where the projections onto the two factors
are given by the idempotent elements $(1,0)$ and $(0,1)$ of $R.$
Likewise, in the example just described of a
module as in Proposition~\ref{P.4}, $N$ is the image of $M$ under the
idempotent element $e_{22}\in R$ (though that element is not
central, and so does not make $N$ a homomorphic image of $M).$
And in the obvious sorts of examples for
Proposition~\ref{P.3}, $N$ is the image of $M$ under a
central nilpotent.

But can we get examples of modules as in those three propositions where
the submodules in question are not images of the actions on $M$ of
single elements of~$R$?

Yes, though the constructions are nontrivial.
For the case of Proposition~\ref{P.2}, let $K$ be any
field, $N_0$ and $N_1$ infinite-dimensional vector
spaces over $K,$ and $M=N_0\oplus N_1.$
Let $R$ be the ring of $\!K\!$-vector space endomorphisms of $M$
spanned over $K$ by the identity endomorphism,
and all $\!K\!$-vector space endomorphisms of
finite rank (i.e., having finite-dimensional images) which
carry $N_0$ into itself and $N_1$ into itself.
It is easy to see that $N_0$ and $N_1$ are simple
nonisomorphic $\!R\!$-submodules of $M$ whose sum is $M,$ but
neither of them is the image of $M$ under the action of
an element of~$R$ (or even the sum of its images under
finitely many such elements).

For the case of Proposition~\ref{P.4}, we can use the same~$M,$
but enlarge $R$ by throwing into the set of maps spanning it
all finite-rank vector-space homomorphisms $N_0\to N_1.$

For the case of Proposition~\ref{P.3},
let us start with an infinite-dimensional
$\!K\!$-vector space $V,$ let $M=V\oplus V,$ and let
$R$ be spanned as a $\!K\!$-vector space by
(i)~the finite-rank $\!K\!$-vector-space
endomorphisms of $V,$ acting {\em alike} on both summands,
(ii)~the finite-rank maps from the first summand $V$ to the second,
and (iii)~the identity map of~$M.$
Letting $N=\{0\}\oplus V < M,$ we see that $N$ is the unique
proper nonzero submodule of $M,$ and that because
the endomorphisms introduced in~(ii) above induce the zero endomaps
of $N$ and $M/N,$ these are isomorphic $\!R\!$-modules; but again,
$N$ is not the sum of the images of finitely many elements of~$R.$

\subsection{Is the isomorphism class of a length-$\!2\!$ module
of a given type determined by the isomorphism classes
of its length-$\!1\!$ subfactors?}\label{SS.detd_by_simple?}

Given a ring $R$ and a module $M$ satisfying
the equivalent conditions of Proposition~\ref{P.1}, the isomorphism
class of $M$ is clearly determined by the common isomorphism
class to which all its length-$\!1\!$ submodules belong.
Similarly, in the situation of Proposition~\ref{P.2},
the isomorphism class of $M$ is determined by the
isomorphism classes of its two length-$\!1\!$ summands.

On the other hand, in the situation of Proposition~\ref{P.3},
the structure of $M$ is {\em not} necessarily determined by the common
isomorphism class of $N$ and $M/N.$
For example, let $K$ be any field, and $R$ the
$\!K\!$-subalgebra of the matrix algebra $\mathrm{M}_4(K)$ spanned
by the identity matrix $I$ and the two elements $e_{12}$ and $e_{34}.$
Let $M$ be the $\!R\!$-module of length-$\!4\!$ row vectors
over $K$ of the form $(*,\,*,\,0,\,0),$ and $M'$ the $\!R\!$-module of
vectors of the form $(0,\,0,\,*,\,*).$
These are each easily seen to have unique nontrivial proper submodules,
$N$ and $N',$ consisting respectively of vectors of the
forms $(0,\,*,\,0,\,0),$ and $(0,\,0,\,0,\,*).$
The modules $N,$ $M/N,$ $N',$ and $M/N'$ are all isomorphic,
all being $\!1\!$-dimensional vector spaces over
$R/(K\,e_{12}+K\,e_{34})\cong K;$
but $M$ is not isomorphic to $M',$ since on the former, $e_{12}$ acts
nontrivially and $e_{34}$ trivially, while in the latter the
reverse is true.

Similarly, given a ring $R$ and a module $M$ as
in Proposition~\ref{P.4}, the isomorphism class of $M$ need not
be determined by the isomorphism classes of $M/N$ and $N.$
Indeed, if one takes $R$ to be the
$\!K\!$-subalgebra of $\mathrm{M}_4(K)$ spanned by the four
elements $e_{11}+e_{33},$ $e_{22}+e_{44},$ $e_{12},$ and $e_{34},$
and defines $M,$ $N,$ $M'$ and $N'$ as in the preceding
paragraph, one gets the desired example.

(In both the above examples,
$K$ can, more generally, be any division ring.)

I have not thought about whether one can get examples like the
above in which $M$ and $M'$ are faithful $\!R\!$-modules.

\vspace{1em}
We now drop the length-$\!2\!$ condition.
A topic for which we can get strong results is that of

\section{Submodule-lattices of finite-length modules with no
isomorphic simple subfactors}\label{S.non_iso}

By ``no isomorphic simple subfactors'' we mean, of course,
that for some/every chain of submodules $\{0\} = M_0 < \dots < M_n = M$
with all subfactors $M_i/M_{i-1}$ simple, no two of those
subfactors are isomorphic.
The ``some'' and ``every'' cases are equivalent because, by the
Jordan–Hölder theorem, for any $M,$ any two such chains give the same
family of isomorphism classes of subfactors, though in general
differently arranged.

Note that if a module $M$ of finite length has the above
``no isomorphic {\em simple} subfactors'' property, then it in
fact has the property that for any strictly increasing chain of
submodules of $M$ (not necessarily having simple subfactors)
no two of the subfactors arising from that chain can be
isomorphic, since if the chain had such isomorphic subfactors,
then on refining that chain to one with all subfactors simple,
the subchains corresponding to the isomorphic subfactors
of the original chain would have isomorphic simple subfactors.

This reformulation in terms of finite chains not
necessarily having simple subfactors
is meaningful for modules that are not necessarily of finite length.
Since the next lemma holds without the finite length restriction,
I will prove it in that general context, though we will only
use it in the finite-length case.

\begin{lemma}\label{L.=>distrib}
If a module $M$ has no chain of submodules
$\{0\} = M_0 < \dots < M_n = M$ with two isomorphic factor-modules
$M_i/M_{i-1}\cong M_j/M_{j-1}$ $(i\neq j),$
then the lattice of submodules of $M$ is distributive.
\end{lemma}

\begin{proof}
The lattice of submodules of any module is modular, hence
if the lattice of submodules of a module $M$
is not distributive, it must, by
\cite[Theorem~2(ii), p.\,80]{Gratzer} have a sublattice of the form
\vspace{-2.5em}\\
\begin{equation}\begin{minipage}[c]{35pc}\label{d.M3}
\begin{picture}(100,100)
\put(180,50){
\put(0,26){$M_{i+1}$}
\put(-26,0){$M_{i,0}$}
\put(1,0){$M_{i,1}$}
\put(26,0){$M_{i,2}$}
\put(1,-26){$M_{i-1}$}
\put(-1,22){\line(-1,-1){11}}
\put(9,22){\line(0,-1){11}}
\put(19,22){\line(1,-1){11}}
\put(-15,-5){\line(1,-1){11}}
\put(9,-5){\line(0,-1){11}}
\put(32,-5){\line(-1,-1){11}}
}
\end{picture}
\end{minipage}\end{equation}
\vspace{-2.5em}\\
A standard argument shows that in this case, all six
one-step inclusions in the above diagram have isomorphic
quotient modules.
(Indeed, $M_{i+1}/M_{i,0}\cong M_{i,1}/M_{i-1}\cong
M_{i+1}/M_{i,2}\cong M_{i,0}/M_{i-1}\cong
M_{i+1}/M_{i,1}\cong M_{i,2}/M_{i-1}.)$
Hence if the lattice of submodules of
$M$ is not distributive, $M$ has a strictly increasing chain of
submodules with two isomorphic subfactors,
which is the desired implication in contrapositive form.
\end{proof}

(However, the {\em converse} to the above Lemma is {\em not} true, as
can be seen from the existence of modules as
in Proposition~\ref{P.3}(i).)

Let us now recall a standard structure theorem for finite
distributive lattices.

Let ${\bf f.DLat}_{0,1}$ denote the category of all finite nonempty
distributive lattices, having for morphisms the maps that
respect meets and joins, and also respect least and greatest elements,
denoted $0$ and $1,$ these being regarded as zeroary operations.
Let ${\bf f.Poset}$ denote the category of all finite
partially ordered sets and isotone maps.
In each of those categories, let $\{0,1\}$ denote the
$\!2\!$-element object with $0<1.$
Then there are contravariant representable functors
\begin{equation}\begin{minipage}[c]{35pc}\label{d.<->}
$\r{Hom}(-,\{0,1\}):\ {\bf f.DLat}_{0,1} \to {\bf f.Poset}^\r{op},$
\hspace{3em}
$\r{Hom}(-,\{0,1\}):\ {\bf f.Poset} \to {\bf f.DLat}_{0,1}^\r{op},$
\end{minipage}\end{equation}
which are mutually right adjoint, and yield a contravariant
equivalence between ${\bf f.DLat}_{0,1}$ and ${\bf f.Poset}.$
Namely, given a finite distributive lattice $L,$ we
make $\r{Hom}(L,\,\{0,1\})$ a poset by
letting $f \geq g$ if and only if
$\{a\in L\,|\,f(a)=1\}\supseteq \{a\in L\,|\,g(a)=1\},$
while given a poset $P,$ we likewise regard maps $f: P\to\{0,1\}$ as
determined by their ``up-sets'' $\{p\in P\,|\,f(p)=1\},$ and
we see that the lattice operations on $\{0,1\},$ regarded
as poset maps $\{0,1\}\times\{0,1\}\to \{0,1\},$ induce
lattice operations on the sets $\r{Hom}(P,\{0,1\})$
corresponding to the union and intersection operations on up-sets,
with the obvious descriptions of the zeroary operations $0$ and~$1.$
The composites of these constructions are isomorphic to the identity
functors.

Note that
\begin{equation}\begin{minipage}[c]{35pc}\label{d.card=length}
For $L\in {\bf f.DLat}_{0,1},$ the length of $L$ is equal
to the cardinality of $\r{Hom}(L,\{0,1\}).$
\end{minipage}\end{equation}

Indeed, under the duality~\eqref{d.<->}, chains in $L$ correspond
to chains of up-sets in the corresponding poset; and one
sees that maximal chains of the latter sort are those
that add one element at each step.

(Digression: One can equally easily describe a contravariant
equivalence between these same two categories by using the
order-theoretic {\em opposites} of the above functors,
partially ordering lattice homomorphisms $L\to\{0,1\}$ by
letting $f \geq g$ if and only if
$\{a\in L\,|\,f(a)=0\}\supseteq \{a\in L\,|\,g(a)=0\},$
and making a lattice out of the set of isotone maps
$P\to\{0,1\}$ by using union and intersection of {\em down}-sets.
Each choice has its pluses and minuses.
The one used here counts a morphism to $\{0,1\}$ as
``larger'' if it takes a {\em larger} set of elements to $\!1,\!$ but
that situation corresponds to a {\em lower} cut-off line
between elements going to $0$ and elements going to~$1.$
The contravariant equivalence
of the categories ${\bf f.DLat}_{0,1}$ and ${\bf f.Poset}$
is proved in \cite[p.82, Theorem 9 and Corollary 10]{Gratzer} using
the opposites to the versions used here.
The functor ${\bf f.DLat}_{0,1} \to {\bf f.Poset}^\r{op}$
used there is described as taking a lattice $L$ to the poset of its
nonzero join-irreducible elements, and it is easy to verify that
these are precisely the elements $x$ such that the map $L\to\{0,1\}$
taking all elements $\geq x$ to~$1$ and
all other elements to~$0$ is a lattice homomorphism
respecting~$0$ and~$1;$ and, conversely, that for every
morphism $L\to\{0,1\}$ in ${\bf f.DLat}_{0,1},$
the meet of all elements sent to~$1$ will be such an $x.)$

(Incidentally, for either of these choices of
contravariant adjunction, the functors
between the categories of {\em not necessarily finite} lattices
and {\em not necessarily finite} posets
given by the constructions $\r{Hom}(-,\{0,1\})$
likewise form a contravariant adjoint pair, but
their composites are no longer isomorphic to the identity functors.
E.g., consider the case of the poset $P$ of
rational numbers under the standard ordering.)

We can now deduce

\begin{proposition}\label{P.M_P_L}
Let $R$ be a ring and $M$ an $\!R\!$-module of finite length
$n,$ such that for some, equivalently, for every composition series
\begin{equation}\begin{minipage}[c]{35pc}\label{d.M0n}
$\{0\} = M_0 < M_1 < \dots < M_n = M$
\end{minipage}\end{equation}
the $n$ subfactors $M_i/M_{i-1}$ are pairwise nonisomorphic.

Let $L$ be the lattice of submodules of $M,$ which is
distributive by Lemma~\ref{L.=>distrib}.
Let us partially order the family $P$ of isomorphism classes
of simple subfactors of $M$ by writing $p\geq q$ if and
only if for every composition series~\eqref{d.M0n} for $M,$
if $M_i/M_{i-1}$ belongs to the isomorphism class $p$ and
$M_j/M_{j-1}$ to the isomorphism class $q,$ then~$i\leq j.$

Then $P\cong\r{Hom}(L,\{0,1\}),$ by the map taking each $p\in P$
to the function $L\to\{0,1\}$ having value $1$ on
those submodules of $M$ that have $p$ among their simple subfactors,
and $0$ on those that do not.

Hence, likewise, $L\cong\r{Hom}(P,\{0,1\}),$ by the map taking
each $N\in L$ to the function which sends each $p\in P$ to $1$ if
$p$ is a subfactor of $N,$ and $0$ otherwise.
\end{proposition}

\begin{proof}[Sketch of proof]
$L$ has length $n$ by~\eqref{d.M0n}, hence in view of the
contravariant equivalence~\eqref{d.<->}, it is isomorphic
to the lattice of up-sets of the poset $\r{Hom}(L,\,\{0,1\}),$
which will have cardinality~$n.$

For each $p\in P,$ it is easy to check that the map
$L\to\{0,1\}$ induced by $p$ as described in the lemma is
indeed a lattice homomorphism respecting~$0$ and~$1.$
(The case that takes a bit of thought is showing
that it respects meets.)
Moreover, distinct elements of $P$ clearly give distinct homomorphisms;
and under the ordering we have defined on elements of $P,$
{\em larger} elements appear
{\em earlier} in all composition series for $M,$ hence determine
larger elements of $\r{Hom}(L,\,\{0,1\});$ so our map
$P\to\r{Hom}(L,\,\{0,1\})$ respects $\leq.$
It is likewise easily seen to respect~$\not\leq.$

Since $P$ has cardinality $n,$ this construction gives all members of
$\r{Hom}(L,\,\{0,1\}),$ and hence indeed describes an order isomorphism
$P\to\r{Hom}(L,\,\{0,1\}).$

The final observation is easily deduced from the fact that
the functors~\eqref{d.<->} are, up to isomorphism, inverse
to one another.
\end{proof}

We shall now show that {\em every} isomorphism class of
finite distributive lattices, equivalently, every
isomorphism class of finite posets, arises as above from
an easily described module $M$ over an easily described ring~$R.$

\begin{theorem}\label{T.oAoE}
Let $D$ be any division ring, $n$ a positive integer, $T_n(D)$ the
ring of upper-triangular matrices over $D,$ $\r{Diag}_n(D)$
the subring of all diagonal matrices, and $D^n$ the right
$\!T_n(D)\!$-module of length-$\!n\!$ rows of elements of $D.$

Then for any distributive lattice $L$ of length $n,$ there
exists a subring $R\subseteq T_n(D)$ containing $\r{Diag}_n(D)$
such that as an $\!R\!$-module, $D^n$ has length $n,$ its $n$
subfactors are pairwise nonisomorphic, and its lattice of submodules
is isomorphic to $L.$
\end{theorem}

\begin{proof}
Let us write $L$ as the lattice of up-sets of an
$\!n\!$-element poset $P.$
The partial ordering of $P$ admits a strengthening to a total
ordering, isomorphic to the standard ordering of $\{1,\dots,n\}.$
Hence for notational convenience, we can assume that
\begin{equation}\begin{minipage}[c]{35pc}\label{d.P=}
$P$ is a partially ordered set with underlying
set $\{1,\dots,n\},$ and ordering $\leq_P$ such that
\end{minipage}\end{equation}
\begin{equation}\begin{minipage}[c]{35pc}\label{d.leq_P}
$i\leq_P j\implies i\leq j$ \ (i.e., the standard ordering
of $\{1,\dots,n\}$ is a linearization of $\leq_P)$
\end{minipage}\end{equation}
and
\begin{equation}\begin{minipage}[c]{35pc}\label{d.L=}
$L$ is the lattice of up-sets of $P,$ under the operations
of union and intersection.
\end{minipage}\end{equation}

We now
\begin{equation}\begin{minipage}[c]{35pc}\label{d.R=}
let $R\subseteq T_n(D)$ be the set of $n\times n$ matrices over $D$
that are zero in all positions $(i,j)$ {\em except} those where
$i \leq_P j,$ and are allowed to have arbitrary values in
$D$ in those positions.
\end{minipage}\end{equation}

In view of~\eqref{d.leq_P}, the matrices described in~\eqref{d.R=}
are indeed upper triangular,
and since $i\leq_P i$ for all~$i,$ $R$ contains $\r{Diag}_n(D).$
To see that $R$ is a subring of $T_n(D),$ note that among the elements
$e_{ij}$ $(i\leq_P j)$ that span $R$ over $D,$
any two with nonzero product, $e_{ij}$ and $e_{jk},$
will satisfy $i\leq_P j\leq_P k,$ so their product
$e_{ik}$ is also in~$R.$

Turning to the module $M=D^n,$ the fact that $R$ is a ring
of upper triangular matrices implies that for each $i\in\{0,\dots,n\},$
the subset $M_i\subseteq D^n$ consisting of $\!n\!$-tuples in which
the first $n{-}i$ entries are zero and the remaining~$i$
are unrestricted is an $\!R\!$-submodule, giving us
a chain $\{0\}=M_0 < M_1  < \dots < M_n = M.$
Each factor-module $M_i/M_{i-1}$ $(i=1,\dots,n)$ is a copy
of $D$ acted on only by the $\!i\!$-th diagonal components
of members of $R,$ so since those components are independent
of one another, these subfactors are nonisomorphic as $\!R\!$-modules.

What are the $\!R\!$-submodules of $M$ under this action?
For $i=1,\dots,n,$ let $x_i\in D^n$ denote the element
with $1$ in the $\!i\!$-th position and $0$ in all the rest.
Then if $N$ is an $\!R\!$-submodule of $D^n,$
the fact that $R$ contains all the diagonal elements $e_{ii}$
implies that $N$ is spanned over $D$ by some subset of the $x_i.$
From the fact that $R$ is the span over $D$ of
$\{e_{ij}\,|\,i\leq_P j\},$ it is easy to see that the subsets of
$\{x_1,\dots,x_n\}$ whose spans over $D$
are $\!R\!$-submodules are precisely those
indexed by up-sets of $P;$ so the lattice of $\!R\!$-submodules of
$M$ is indeed isomorphic to $\r{Hom}(P,\{0,1\})\cong L.$
\end{proof}

\section{Further notes on finite-length modules without
isomorphic simple subfactors}\label{S.non_iso+}

I left the following observation out of Theorem~\ref{T.oAoE}
because it was not part of the main goal of that theorem:

\begin{corollary}[to proof of Theorem~\ref{T.oAoE}]\label{C.subrings}
In the context of Theorem~\ref{T.oAoE}, the subrings
of $T_n(D)$ that contain $\r{Diag}_n(D)$ are precisely those
constructed as in the proof of that theorem from
posets~\eqref{d.P=} satisfying~\eqref{d.leq_P}.

In particular, every subring $R\subseteq T_n(D)$
containing $\r{Diag}_n(D)$
has the property that as an $\!R\!$-module, $D^n$ has distributive
lattice of submodules, and its $n$ simple subfactors
are pairwise nonisomorphic.
\end{corollary}

\begin{proof}
It is clear from the proof of Theorem~\ref{T.oAoE}
that every subring of $T_n(D)$ containing $\r{Diag}_n(D)$
is spanned by a set of elements $e_{ij}$ $(i\leq j)$ which
is closed under multiplication and contains all $e_{ii},$
and that every such set of elements corresponds to a partial
ordering of $\{1,\dots,n\}$ of the indicated sort.
\end{proof}

The construction of Theorem~\ref{T.oAoE} is convenient;
but it can be vastly generalized.
E.g.,

\begin{proposition}\label{P.more_general_dist}
Let $F$ be a field and $R_{11},\dots,R_{nn}$ $\!F\!\!$-algebras, and
for each
$i=1,\dots,n,$ let $N_i$ be a faithful simple $\!R_{ii}\!$-module.
Let $T_n(N_1,R_{11};\dots;N_n,R_{nn})$ be the $\!F\!\!$-algebra of
$\!F\!\!$-vector-space endomorphisms of $M=N_1\times\dots\times N_n$
represented by $n\times n$ upper triangular matrices in which the
entry at each $(i,i)$ position is the action of a member of
$R_{ii}$ on $N_i,$ while the entries allowed at other positions
$(i,j)$ with $i<j$ are arbitrary $\!F\!\!$-vector-space
homomorphisms $N_i\to N_j.$

Then for every $\!F\!\!$-subalgebra $R$
of $T_n(N_1,R_{11};\dots;N_n,R_{nn})$
containing the full diagonal subalgebra, the set of pairs
$(i,j)$ such that $R$ has elements with nonzero $\!(i,j)$\!-component
is a partial order relation $\leq_P$ on $\{1,\dots,n\},$ and
\begin{equation}\begin{minipage}[c]{35pc}\label{d.M_props}
as an $\!R\!$-module, $M$ has length $n,$ nonisomorphic
simple subfactors, and lattice of submodules isomorphic to
the lattice of up-sets of the poset $(\{1,\dots,n\},\,\leq_P).$
\end{minipage}\end{equation}

Moreover, every partial ordering $\leq_P$ on $\{1,\dots,n\}$
satisfying~\eqref{d.leq_P} can be realized
{\rm(}not necessarily uniquely{\rm)} by such a subalgebra.
\end{proposition}

\begin{proof}[Sketch of proof]
The description of $T_n(N_1,R_{11};\dots;N_n,R_{nn})$
makes sense, since it is easy to see that the sort of maps
allowed in the $(i,j)$ position can be composed with
the sort allowed in the $(j,k)$ position, giving maps
of the sort allowed in the $(i,k)$ position.

Note that if $R$ as in the statement of the proposition
has an element with nonzero component in the $(i,j)$ position, then
it has an element whose {\em only} nonzero component is in that
position, obtained by left and right multiplication by the
identity elements of $R_{ii}$ and $R_{jj}$ respectively.

We need to show that if $R$ has an element whose only nonzero
component is in the $(i,j)$ position, and likewise has such
an element for the $(j,k)$ position,
then it has such an element for the $(i,k)$ position.
Let $u$ and $v$ respectively be elements of the first two sorts.
Since $u$ and $v$ are nonzero, there are elements
$x\in N_i$ and $y\in N_j$ such that $xu\neq 0$ and $yv\neq 0.$
Since $N_j$ is simple, there is some $w\in R_{jj}$
that carries $xu$ to~$y.$
Thus $uwv,$ which lies in the $(i,k)$ position, carries
$x\in N_i$ to the nonzero value $yv\in N_k,$ and so is indeed a
nonzero map.
So the set of positions $(i,j)$ at which $R$ has nonzero
elements does indeed describe a partial ordering on $\{1,\dots,n\}.$

The same reasoning as in Theorem~\ref{T.oAoE} now shows that $M$
satisfies~\eqref{d.M_props}.

Since all the modules $N_i$ are nonzero $\!F\!$-vector spaces, we
can construct subrings $R\subseteq T_n(N_1,R_{11};\dots;N_n,R_{nn})$
such that the set of positions $(i,j)$
where elements of $R$ have nonzero entries
realizes every partial ordering $\leq_P$ of $\{1,\dots,n\}$ such that
$i\leq_P j\implies i\leq j.$

But as noted parenthetically in the last sentence of the
proposition, these subrings need not be unique.
Roughly speaking, there may be some ``nice'' structure on the
$N_i$ such that the class of homomorphisms among
those modules that respect that structure
is closed under composition and addition, and includes all
the members of the $R_{ii};$ so the above reasoning also
applies to the subring of $T_n(N_1,R_{11};\dots;N_n,R_{nn})$ consisting
of elements {\em all} of whose entries respect that structure,
yielding subalgebras with the desired properties which are not the
largest such subalgebras.
For example, if $K$ is an overfield of $F,$ and all the $R_{ii}$
are given with $\!K\!$-algebra structures extending their
$\!F\!$-algebra structures, so that
the $N_i$ are also $\!K\!$-vector spaces, and $n>1,$ then the
upper triangular ring whose component
maps $N_i\to N_j$ are not merely $\!F\!$-linear but
$\!K\!$-linear constitutes such a proper
subring of $T_n(N_1,R_{11};\dots;N_n,R_{nn}).$
\end{proof}

The above construction is still far from giving all pairs
$(R,\,M)$ satisfying~\eqref{d.M_props}.
In the pairs constructed above, note that
every $\!R\!$-submodule of $M$ is the image in $M$
of a member of $R$ (one with $\!1\!$'s at
certain locations on the diagonal, and $\!0\!$'s everywhere else).
But examples were given in Section~\ref{SS.curious}
of length-$\!2\!$ modules over rings $R$ having no elements of $R$
mapping them onto their length-$\!1\!$ submodules.

Finally, let us generalize the results on endomorphism rings
in Proposition~\ref{P.2}(iv) and Proposition~\ref{P.4}(ii).

By the {\em connected components} of a poset $P,$ we understand
the equivalence classes of elements of $P$ under the equivalence
relation generated by the order relation ${\leq_P}.$
And let us call a module {\em product-indecomposable} if it
is not a direct product of two nontrivial submodules.

\begin{proposition}\label{P.End_N}
Let $R$ be a ring, $M$ an $\!R\!$-module of finite length having
no isomorphic simple subfactors, and $P$ the poset
of isomorphism classes of its simple subfactors, partially
ordered as in~Proposition~\ref{P.M_P_L}.

Then the following conditions are equivalent:

{\rm(i)} \ The poset $P$ is connected.

{\rm(ii)}\, $\r{End}(M)$ is a division ring.

{\rm(iii)}  $M$ is product-indecomposable as an $\!R\!$-module.

In general, $M$ has a unique decomposition as a direct
product of product-indecomposable submodules, corresponding
to the decomposition of the poset $P$ into connected components,
and there are no nonzero $\!R\!$-module homomorphisms
between distinct summands in this decomposition; so $\r{End}(M)$
is the direct product of their division rings of endomorphisms.
\end{proposition}

\begin{proof}
Given any $f\in\r{End}(M),$ one can see, by taking
a composition series for $M$ beginning with a composition
series for $\r{ker}(f),$ that the up-sets of $P$ corresponding to
the $\!R\!$-modules $\r{ker}(f)$ and $M/\r{ker}(f) \cong f(M)$
are disjoint and have union $P.$
Hence $\r{ker}(f)$ and $f(M)$ have intersection zero and
sum $M,$ i.e., $M=\r{ker}(f)\oplus f(M).$

If, as in~(i), $P$ is connected, then it has no nontrivial
decomposition into disjoint up-sets, hence every
$f\in\r{End}(M)\setminus\{0\}$ must have
$\r{ker}(f)=\{0\}$ and $f(M)=M,$
i.e., must be invertible, so (i)$\!\implies\!$(ii).
Clearly (ii)$\!\implies\!$(iii).

We can now prove (iii)$\!\implies\!$(i),
along with the assertions about the general situation:
If we decompose $P$ into its connected components, these will be
up-sets whose union is $P$ and each of which has empty intersection
with the union of the others; hence they correspond to a family
of submodules whose sum is $M,$ and each of which has
zero intersection with the sum of the others; i.e., to a
direct product decomposition of $M.$
In particular, (iii)$\!\implies\!$(i).
In general, there can be no nontrivial homomorphisms among these
summands because no two have a simple subfactor in common;
thus $\r{End}(M)$ will be the direct product of their endomorphism
rings, and since each has a connected
poset of isomorphism classes of simple subfactors, each of
these endomorphism rings is, by (i)$\!\implies\!$(ii), a division ring.
\end{proof}

A result similar to the above implication (iii)$\!\implies\!$(ii)
is \cite[p.23, Corollary~1.4.1]{Lambek},
which says that if a module $M$ of finite length
(but without our ``no isomorphic simple subfactors'' hypothesis)
is product-indecomposable, then every endomorphism
of $M$ is either invertible or nilpotent.
(Modules as in Proposition~\ref{P.3} above show that
such $M$ can indeed have nontrivial nilpotent endomorphisms.)

Looking at Proposition~\ref{P.End_N},
it is tempting to hope for more general results concerning
homomorphisms {\em among} modules none of which
have isomorphic simple subfactors.
But such results would be limited if additional conditions were
not brought in, in view of the example in
Section~\ref{SS.detd_by_simple?}
showing that two modules $M$ and $M'$ as in Proposition~\ref{P.4}
having $N\cong N'$ and $M/N\cong M'/N'$ can fail to be isomorphic; in
which case one sees that $\r{Hom}(M,M')=\{0\},$
though $\r{Hom}(M,M)$ and $\r{Hom}(M',M')$ are division rings.

\needspace{2em}
\section{Some observations on finite-length modules \\
not required to have pairwise nonisomorphic
simple subfactors}\label{S.general}

In Section~\ref{S.length_2} above, the four
sorts of length-$\!2\!$ modules described were sufficiently
different in their structures, and those within each
class sufficiently similar, that the classification
seemed a natural one, without posing any abstract criterion
for what should constitute ``the same sort'' of module
(though, of course, other distinctive features can be of
interest, as noted in Section~\ref{SS.length_2}).
Likewise, in Section~\ref{S.non_iso} the easily
described structure of the lattice of submodules turned out to
be a natural way of classifying finite-length modules
which satisfy the ``no isomorphic simple subfactors'' condition.

However, no such classification is evident to me for
finite length modules not assumed to satisfy that condition.

Nevertheless, a generalization of the triangular matrix
construction of Theorem~\ref{T.oAoE} yields large classes
of examples; let us look at some of them.

The idea is to consider subrings of $T_n(D)$ which are no
longer required to contain the full diagonal subring $\r{Diag}_n(D).$
Rather, given an equivalence
relation $\sim$ on $\{1,\dots,n\},$ let us define
\begin{equation}\begin{minipage}[c]{35pc}\label{d.Diag_tilde}
$\r{Diag}_{n,\sim}(D)\ =\ \{c_1 e_{11}+\dots+c_n e_{nn}\in T_n(D)\ |\ %
\forall\,i,j\in\{1,\dots,n\},\ i\sim j\!\implies\! c_i=c_j\},$
\end{minipage}\end{equation}
and consider subrings $R$
of $T_n(D)$ containing $\r{Diag}_{n,\sim}(D),$ and such that
the diagonal components of all elements of $R$ lie in that subring.
The $\!R\!$-module~$M=D^n$ again has the composition series
\begin{equation}\begin{minipage}[c]{35pc}\label{d.comp_ser}
$\{0\}=M_0 < M_1  < \dots < M_n = M,$ where
$M_i = \{0\}^{n-i}\times D^i\ \subseteq\ D^n,$
\end{minipage}\end{equation}
and an element of $R$ again acts on the subfactor $M_i/M_{i-1}$ via
its $(i,i)$ coordinate, but now this tells us that subfactors
$M_i/M_{i-1}$ and $M_j/M_{j-1}$ are isomorphic if and only if $i\sim j.$

In the case where $\sim$ makes all of $1,\dots,n$ equivalent,
our rings $R$ of upper triangular matrices over $D$
have constant diagonals.
The smallest example is the ring of such elements with all
off-diagonal entries zero; the lattice of $\!R\!$-submodules of $M$
is then the lattice of all $\!D\!$-vector-subspaces of $D^n.$
(For $n=2$ these are cases of Proposition~\ref{P.1}.)

At the opposite extreme, if $R$ is the full ring of upper
triangular matrices with constant diagonals, we find that for each $i,$
any nonzero member of $D^n$ whose first nonzero coordinate
is the $\!i\!$-th generates the submodule consisting of all
$\!n\!$-tuples that are zero through the $\!i{-}1\!$-st coordinate,
and we find that the lattice of submodules of $M$ is a
length-$\!n\!$ chain.
(The $n=2$ case here falls under Proposition~\ref{P.3}.)

Suppose, rather, that for some $1 < n_0 < n$ we let $R$ consist
of those upper triangular matrices, again with constant diagonals,
which are required to be $0$ in the $(i,j)$ coordinate
for all $i<j$ unless $i\leq n_0<j$ (so that they have a rectangle
of unrestricted coordinates going up and to the right from the
$(n_0,\,n_0{+}1)$ position).
Then a submodule of $M$ is
the sum of an arbitrary $\!D\!$-subspace of the space
of elements with support in the first $n_0$ coordinates, and a subspace
with support in the final
$n{-}\,n_0$ coordinates, subject to the condition that if the former
space is nonzero, the latter must be the full space of such elements.
Thus, the diagram of subspaces consists of a copy of the
diagram of subspaces of an $\!n_0\!$-dimensional $\!D\!$-vector
space, joined at the bottom to the top of a copy of the diagram
of subspaces of an $\!n{-}n_0\!$-dimensional space.
(The reader might work out how this changes if we instead
give $R$ such a rectangle of coordinates going up and
to the right from the diagonal position $(n_0,n_0),$ subject only
to the condition that
the $(n_0,n_0)$ coordinate equal the other diagonal coordinates.)

Moving to cases where the equivalence relation $\sim$ has
equivalence classes that are neither singletons nor the whole
set $\{1,\dots,n\},$ let us start with the easy case where
$n=3$ and $R$ is spanned by
\begin{equation}\begin{minipage}[c]{35pc}\label{d.11+22,3}
$e_{11}+e_{22},$ \ $e_{33}.$
\end{minipage}\end{equation}
There, these elements are central idempotents, and the
$\!R\!$-submodules of $D^3$ are uniquely expressed as sums of
$\!D\!$-subspaces of the $\!2\!$-dimensional subspace of
elements $(*,*,0)$ and the $\!1\!$-dimensional
subspace of elements $(0,0,*);$ so the lattice of these
subspaces is the direct product of the length-$\!2\!$ lattice
of subspaces of the former space, and the $\!2\!$-element
lattice of subspaces of the latter.

Suppose now that we throw into that subring of $T_3(D)$ one more
basis-element, $e_{13},$ letting our new $R$ be spanned over $D$ by
\begin{equation}\begin{minipage}[c]{35pc}\label{d.&13}
$e_{11}+e_{22},$ \ $e_{33},$ \ $e_{13}.$
\end{minipage}\end{equation}

An $\!R\!$-submodule of $D^3$ is now any subspace which is, as
before, closed under the projection to the first two coordinates, and
under the projection to the final coordinate, but also has the property
that if it contains any element with first coordinate nonzero,
then it also contains the subspace of all elements
of the form $(0,0,*).$
Thus, ``most'' submodules of $M$ contain the latter
submodule, and hence are determined by the subspace
of $D^2$ comprising their first two coordinates; the
only exceptions being the subspace of elements of the form $(0,*,0),$
and the subspace $\{(0,0,0)\}.$
So the lattice of subspaces of $R$ looks like
the left-hand diagram of
\begin{equation}\begin{minipage}[c]{35pc}\label{d.&13&picture}
\begin{picture}(100,115)
\put(80,80){
\put(0,17){$\boldsymbol{\cdot}$} 
\put(-26,-10){$\boldsymbol{\cdot}$} 
\put(-13,-10){$\boldsymbol{\cdot}$} 
\put(-0,-10){$\boldsymbol{\dots}$} 
\put(26,-10){$\boldsymbol{\cdot}$} 
\put(1,-36){$\boldsymbol{\cdot}$} 
\put(-4,12){\line(-1,-1){12}} 
\put(0,12){\line(-1,-2){06}} 
\put(12,12){\line(1,-1){12}} 
\put(-17,-15){\line(1,-1){12}} 
\put(-7,-15){\line(1,-2){06}} 
\put(25,-15){\line(-1,-1){12}} 
\put(5,-40){\line(0,-1){12}} 
\put(-22,-16){\line(0,-1){14}} 
\put(-17,-40){\line(1,-1){12}} 
\put(-26,-40){$\boldsymbol{\cdot}$} 
\put(1,-60){$\boldsymbol{\cdot}$} 
\put(200,27){$\boldsymbol{\cdot}$} 
\put(174,0){$\boldsymbol{\cdot}$} 
\put(187,0){$\boldsymbol{\cdot}$} 
\put(202,0){$\boldsymbol{\dots}$} 
\put(226,0){$\boldsymbol{\cdot}$} 
\put(201,-26){$\boldsymbol{\cdot}$} 
\put(196,22){\line(-1,-1){12}} 
\put(200,22){\line(-1,-2){06}} 
\put(212,22){\line(1,-1){12}} 
\put(183,-5){\line(1,-1){12}} 
\put(193,-5){\line(1,-2){06}} 
\put(225,-5){\line(-1,-1){12}} 
\put(170,-06){\line(-1,-1){14}} 
\put(200,-30){\line(-1,-1){12}} 
\put(157,-30){\line(1,-1){12}} 
\put(150,-26){$\boldsymbol{\cdot}$} 
\put(174,-50){$\boldsymbol{\cdot}$} 
\put(236,-06){\line(1,-1){14}} 
\put(210,-30){\line(1,-1){12}} 
\put(248,-30){\line(-1,-1){12}} 
\put(250,-26){$\boldsymbol{\cdot}$} 
\put(226,-50){$\boldsymbol{\cdot}$} 
\put(183,-54){\line(1,-1){12}} 
\put(225,-54){\line(-1,-1){12}} 
\put(201,-75){$\boldsymbol{\cdot}$} 
}
\end{picture}
\end{minipage}\end{equation}

We can go farther, and look at the subring of the $4{\times}4$
triangular matrix ring
$T_4(D)$ whose diagonal coordinates are again restricted
only by the condition that the first two are equal,
and with, in addition to the non-diagonal element used
above, another non-diagonal element which
forces submodules of $M$ to allow arbitrary coordinates in
their {\em fourth} position unless the {\em second} of the first
two coordinates is always zero.
Namely, let $R$ be spanned over $D$ by
\begin{equation}\begin{minipage}[c]{35pc}\label{d.&13&24}
$e_{11}+e_{22},$ \ $e_{33},$ \ $e_{44},$ \ $e_{13},$ \ $e_{24}.$
\end{minipage}\end{equation}
The resulting length-$\!4\!$ module structure on $D^4$ has submodule
lattice as in the right-hand diagram of~\eqref{d.&13&picture}.

Can we push this idea still further, without raising the length of
the top part of the structure beyond $2$?
Perhaps surprisingly, yes; for example, using the action on $D^5$
of the subring of $T_5(D)$ spanned over $D$ by
\begin{equation}\begin{minipage}[c]{35pc}\label{d.&13&24&}
$e_{11}+e_{22},$ \ $e_{33},$ \ $e_{44},$ \ $e_{55},$
\ $e_{13},$ \ $e_{24},$ \ $e_{15}+e_{25}.$
\end{minipage}\end{equation}
Here the last element on that list insures that a submodule $N$
of $M$ will contain all elements $(0,0,0,0,x)$ unless
every $(c_1,c_2,c_3,c_4,c_5)\in N$ satisfies $c_1+c_2=0.$
(I won't try to draw the diagram.)
One can in fact get such finite length modules whose lattices
have such attachments at $d$ distinct spots on their top diagrams
for any finite $d\leq \r{card}(D)+1.$

Incidentally, given the above sort of description of a
subring $R$ of $T_n(D),$ one can easily describe a subring $R'$
of $T_n(D)$ whose action on $D^n$
gives a module whose submodule-lattice diagram is
that of the action of $R$ on $D^n$ turned upside down, by everywhere
replacing, in the
description of $R,$ elements $e_{ij}$ by $e_{n+1-j, n+1-i}.$
(This process can be thought of as applying the duality
$\r{Hom}(-,D)$ to the action of $R$ on the finite-dimensional
$\!D\!$-vector-space $D^n.$
The result is a left $\!R\!$-module structure on the
space of height-$\!n\!$ column vectors over $D,$ which,
in view of the contravariant action of $\r{Hom}(-,D),$
will indeed have lattice of submodules opposite to
that of the action of $R$ on $D^n.$
By formal reversal of both ring and module operation-order, this
can be turned into a right action of $R^\r{op}$ on the space of
row vectors $(D^\r{op})^n.$
Since the sort of reasoning we have been using to get
our descriptions of submodule-lattices does not depend on the
choice of division ring $D,$ we can replace the underlying
division ring $D^\r{op}$ in such a ring and module
by $D,$ getting, as claimed, an action on~$D^n$
of our flipped triangular matrix ring
having submodule lattice opposite to the one we started with.)

Let's look briefly at one more family of modules $M{:}$ those
whose lattice of submodules form a chain of length~$3,$
$\{0\} = M_0 < M_1 < M_2 < M_3 = M.$
We can divide these into six sorts, characterized by the properties:
\begin{equation}\begin{minipage}[c]{35pc}\label{d.same_N_same_exts}
$M_3/M_2\ \cong\ M_2/M_1\ \cong\ M_1/M_0,$
and $M_3/M_1\ \cong\ M_2/M_0,$
\end{minipage}\end{equation}
\begin{equation}\begin{minipage}[c]{35pc}\label{d.same_N_diff_exts}
$M_3/M_2\ \cong\ M_2/M_1\ \cong\ M_1/M_0,$
but $M_3/M_1\ \not\cong\ M_2/M_0,$
\end{minipage}\end{equation}
\begin{equation}\begin{minipage}[c]{35pc}\label{d.top_N_diff}
$M_3/M_2\ \not\cong\ M_2/M_1\ \cong\ M_1/M_0,$
\end{minipage}\end{equation}
\begin{equation}\begin{minipage}[c]{35pc}\label{d.middle_N_diff}
$M_3/M_2\ \cong\ M_1/M_0\ \not\cong\ M_2/M_1,$
\end{minipage}\end{equation}
\begin{equation}\begin{minipage}[c]{35pc}\label{d.bottom_N_diff}
$M_3/M_2\ \cong\ M_2/M_1\ \not\cong\ M_1/M_0,$
\end{minipage}\end{equation}
\begin{equation}\begin{minipage}[c]{35pc}\label{d.all_diff}
$M_3/M_2,$ $M_2/M_1,$ $M_1/M_0$ all nonisomorphic
(as in Section~\ref{S.non_iso}).
\end{minipage}\end{equation}

Examples of all of these cases can be realized by actions of subrings
$R$ of $T_3(D)$ on $D^3$ such that the only $\!R\!$-submodules thereof
are $\{0\}^3 < (\{0\}^2{\times}D) < (\{0\}{\times}D^2) < D^3.$
The subrings $R$ for these six cases are spanned over $D$ by
\begin{equation}\begin{minipage}[c]{35pc}\label{d.R_same_N_same_exts}
$e_{11}+e_{22}+e_{33},$ \ $e_{12}+e_{23},$ \ $e_{13}$
\ (example of~\eqref{d.same_N_same_exts}),
\end{minipage}\end{equation}
\begin{equation}\begin{minipage}[c]{35pc}\label{d.R_same_N_diff_exts}
$e_{11}+e_{22}+e_{33},$ \ $e_{12},$ \ $e_{23},$ \ $e_{13}$
\ (example of~\eqref{d.same_N_diff_exts}),
\end{minipage}\end{equation}
\begin{equation}\begin{minipage}[c]{35pc}\label{d.R_top_N_diff}
$e_{11}+e_{22},$ \ $e_{33},$ \ $e_{12},$ \ $e_{23},$ \ $e_{13}$
\ (example of~\eqref{d.top_N_diff}),
\end{minipage}\end{equation}
\begin{equation}\begin{minipage}[c]{35pc}\label{d.R_middle_N_diff}
$e_{11}+e_{33},$ \ $e_{22},$ \ $e_{12},$ \ $e_{23},$ \ $e_{13}$
\ (example of~\eqref{d.middle_N_diff}),
\end{minipage}\end{equation}
\begin{equation}\begin{minipage}[c]{35pc}\label{d.R_bottom_N_diff}
$e_{11},$ \ $e_{22}+e_{33},$ \ $e_{12},$ \ $e_{23},$ \ $e_{13}$
\ (example of~\eqref{d.bottom_N_diff}),
\end{minipage}\end{equation}
\begin{equation}\begin{minipage}[c]{35pc}\label{d.R_all_diff}
$e_{11},$ \ $e_{22},$ \ $e_{33},$ \ $e_{12},$ \ $e_{23},$ \ $e_{13}$
\ (example of~\eqref{d.all_diff}).
\end{minipage}\end{equation}

The reader might find it instructive to determine the endomorphism
rings of these modules.\vspace{.5em}

As to the big picture, I don't have a sense of how to ``classify''
the many sorts of module-structure on $D^n$ arising from subrings
of $T_n(D)$ with diagonal subrings $\r{Diag}_{n,\sim}(D),$
nor whether finite-length modules
over {\em arbitrary} rings are all of one or another of the ``sorts''
realized by modules constructed in that way.
Perhaps it would help if I knew more about the
structures of finite-length module lattices.

\section{Background and related topics}\label{S.background}

The starting point for this investigation was a question posed
by Friedrich Wehrung (personal communication): \ If $R$ is a
noncommutative right and left principal ideal domain, and an element
$r\in R$ has a factorization $r=pq,$ where $p$ and $q$ are irreducible
elements, must it also have a factorization
$r=q'p'$ where $R/p'R\cong R/pR$ and $R/q'R\cong R/qR$?
This led me to the observation that if it failed to have
such a factorization, then $R/pqR$ would be a ``peculiar''
length-$\!2\!$ $R\!$-module, namely it would satisfy the
condition of Proposition~\ref{P.4}(i).
Further thought led to the $\!4\!$-fold classification of
length-$\!2\!$ modules in Section~\ref{S.length_2} above.
(Wehrung and I did find examples of noncommutative
principal ideal domains with elements
$r$ of the sort in question, which will be noted in~\cite{FW}.)

After I e-mailed a few people about the material now
in Sections~\ref{S.length_2}-\ref{S.length_2+},
Claus Ringel informed me that the $\!4\!$-fold classification
had long been known, even
if not published, leading me to follow further some thoughts I had %
had about extending those results to modules of higher lengths,
which became the content
of Sections~\ref{S.non_iso}-\ref{S.general}.

Some concepts in the literature related to those
considered here are those of
a uniserial module (a module whose submodules form a chain),
a serial module (a direct sum of uniserial modules),
and the Loewy length of a module $M$ (which, when
$M$ has finite length, is the least integer $n$
such that $M$ has a chain of submodules
$\{0\} = M_0 < \dots < M_n = M$ such that each factor
module $M_i/M_{i-1}$ is a direct sum of length-$\!1\!$ submodules).

\section{Acknowledgements}\label{S.ackn}
I am indebted to Fred Wehrung and Claus Ringel for the
motivations noted above, to Ken Brown and
Dolors Herbera
for pointing out, as mentioned in the last paragraph
of Section~\ref{SS.4_oE_&_not}, that rings of triangular matrices
lead to easy examples of modules as in Proposition~\ref{P.4}
(which doubtless helped me come up with the upper triangular matrix
examples in Sections~\ref{S.non_iso}-\ref{S.general}),
and to Ken Goodearl for pointing out the result
in~\cite{Lambek} cited following Proposition~\ref{P.End_N} above,
which inspired that proposition.


\begin{thebibliography}{00}

\bibitem{Gratzer} George Grätzer,
{\em General lattice theory,} Second edition.
Birkhäuser Verlag,
Basel, 1998, xx+663 pp.
MR1670580

\bibitem{MH+NG+VVK} Michiel Hazewinkel, Nadiya Gubareni, and
V.\,V.\,Kirichenko,
{\em Algebras, rings and modules, Vol.\,1,}
Mathematics and its Applications, 575,
Kluwer Academic Publishers,
2004, xii+380 pp.
MR2106764

\bibitem{Lambek} Joachim Lambek,
{\em Lectures on rings and modules,}
Blaisdell Publishing Co. 1966,
viii+184 pp.
MR0206032

\bibitem{Wiki_J-H} Wikipedia,
https://en.wikipedia.org/wiki/Composition\_series, sections on
``Uniqueness: Jordan–Hölder theorem'' and ``For modules''.

\bibitem{FW} Friedrich Wehrung,
{\em A note on similarity classes from
prime decompositions in domains,} in preparation.

\end{thebibliography}
\end{document}